\documentclass[11pt,letterpaper]{article}
\usepackage[T1]{fontenc}
\usepackage{lmodern}
\usepackage[margin=1.05in,top=0.96in,bottom=1.0in,footskip=29pt]{geometry}
\usepackage{amsmath,amssymb,amsthm,booktabs,array,microtype}
\usepackage{tikz}
\usepackage{enumitem,needspace}

\usepackage[hidelinks]{hyperref}
\hypersetup{pdftitle={Nathanson's Deletion Problem and Bases for Finite Cyclic Groups},
  pdfauthor={Xingde Jia and Jian Shen},pdfsubject={Additive number theory}}
\newtheorem{theorem}{Theorem}
\newtheorem{lemma}{Lemma}
\theoremstyle{remark}
\newtheorem*{remark}{Remark}
\newcommand{\Z}{\mathbb Z}
\newcommand{\Q}{\mathbb Q}

\newcommand{\eps}{\varepsilon}
\newcommand{\ee}{\mathbf e}
\newcommand{\diag}{\operatorname{diag}}
\newcommand{\fl}[1]{\left\lfloor #1\right\rfloor}
\newcommand{\cl}[1]{\left\lceil #1\right\rceil}
\newcommand{\res}[2]{[#1]_{#2}}
\newcommand{\abs}[1]{\left|#1\right|}
\newcommand{\hd}[1]{\par\smallskip\noindent\textbf{#1}\enspace}
\newcommand{\davislink}[2]{\href{https://itsdavis.com/solved-conjectures/results/faust-tait-postage-limit/#1/}{\emph{#2}}}
\setlist[enumerate]{leftmargin=2.2em,label=\textup{(\roman*)},itemsep=3pt,topsep=5pt}
\title{\vspace{-2.5em}\bfseries\LARGE Nathanson's Deletion Problem and\\[2pt]
 Bases for Finite Cyclic Groups}
\author{Xingde Jia and Jian Shen\\[0.4em]
Department of Mathematics\\
Texas State University\\
San Marcos, TX 78666}
\date{\vspace{-1.8em}}
\begin{document}
\maketitle
\begin{abstract}
Let $G_k(h)$ be the largest finite exact order that can remain after deleting
$k$ elements from an asymptotic basis of exact order at most $h$.
Jia proved that $G_k(h)$ has order of magnitude $k^{h-1}$ for fixed $h\ge2$.
We prove that
\[
              G_k(h)\sim \frac{2}{(h-1)!}\,k^{h-1}
              \qquad (k\to\infty).
\]
For the lower bound we prove that, for each fixed $d\ge2$, the minimum
size of a subset $A$ of $\mathbb Z/N\mathbb Z$ whose $d$-fold sumset is
the whole group is asymptotic to $(d!N)^{1/d}$. This holds for every
sufficiently large modulus and answers Green's Problem~33 for $d=2$.
We give a self-contained proof by adapting the constructions of
Cinna Davis with OpenAI Codex for two-term cyclic bases and for the
postage stamp problem.
\end{abstract}

\noindent\textit{Keywords.} Asymptotic basis, exact order, cyclic group, sumset, directed circulant.\\
\noindent\textit{2020 Mathematics Subject Classification.} Primary: 11B13; Secondary: 11B75.

\section{Introduction}\label{sec:intro}
For a subset $A$ of an abelian group and a positive integer $r$, let
$rA$ be the set of all sums of exactly $r$ elements of $A$, with
repetitions allowed. Put $0A=\{0\}$. A set $B$ of nonnegative integers
is an \emph{exact asymptotic basis of order $r$} if $rB$ contains every
sufficiently large integer. The least such $r$ is the \emph{exact order}
$g(B)$ of $B$. We put $g(B)=\infty$ if there is no such $r$.

The deletion of one element may destroy the basis property. For example,
the even nonnegative integers together with 1 form a basis of exact order
two. Deleting 1 leaves a set of infinite order. Nathanson~\cite{Nat}
asked how large the order can become when it stays finite. For positive
integers $h$ and $k$, he defined
\[
 G_k(h)=\max\{g(B\setminus F):g(B)\le h,\ F\subseteq B,\ |F|=k,\
                                     g(B\setminus F)<\infty\}.
\]

Since deleting finitely many elements preserves cofiniteness, $G_k(1)=1$.
When $k$ is fixed and $h$ tends to infinity, Nathanson~\cite{Nat} and
Jia~\cite{Jia91} obtained lower bounds of order $h^{k+1}$. Here we fix
$h$ and let $k$ tend to infinity. Nash proved that $G_k(2)=2k+2$ for
all $k\ge1$, as recorded by Jia~\cite[p.~181]{Jia10}.
Jia~\cite{Jia88} proved that $G_k(h)$ has order of magnitude $k^{h-1}$
for each fixed $h\ge2$. Nash's inequality~\cite[Proposition~3]{Nash} gives the following
upper bound, with the leading term also recorded by Jia~\cite[p.~182]{Jia10}.
\begin{equation}\label{eq:upper}
 G_k(h)\le \frac{2}{(h-1)!}\,k^{h-1}+O_h(k^{h-2}).
\end{equation}
For $h=3$, Jia and Shen~\cite[Theorem~3]{JS} proved that
$\liminf_{k\to\infty}G_k(3)/k^2\ge 2/3$. We determine the leading
coefficient for every fixed $h$.

\begin{theorem}\label{thm:main}
For every fixed integer $h\ge2$,
\[
                 \lim_{k\to\infty}\frac{G_k(h)}{k^{h-1}}
                       =\frac{2}{(h-1)!}.
\]
\end{theorem}

In particular, $G_k(3)\sim k^2$, $G_k(4)\sim k^3/3$ and
$G_k(5)\sim k^4/12$.

For a positive integer $N$ put $\Z_N=\Z/N\Z$. Green~\cite[Problem~33]{Green} asked whether
there are infinitely many $N$ for which some $A\subseteq\Z_N$ satisfies
$A+A=\Z_N$ and $|A|=(\sqrt2+o(1))\sqrt N$. He also asked about prime
moduli. We consider sums of any fixed number of elements.

For a positive integer $d$, let $b_d(N)$ be the least size of a set
$A\subseteq\Z_N$ with $dA=\Z_N$. Following Jia and Shen~\cite{JS}, let $m(d,k)$ be
the largest $N$ for which a $k$-element set $C\subseteq\Z_N$ satisfies
$\bigcup_{j=0}^d jC=\Z_N$. Thus the empty sum is permitted in the
definition of $m(d,k)$. Adjoining 0 to $C$ allows us to use exactly $d$
terms. Counting multisets gives
\[
     N\le\binom{b_d(N)+d-1}{d},\qquad m(d,k)\le\binom{k+d}{d}.
\]
Both bounds are asymptotically sharp.

\begin{theorem}\label{thm:cyclic}
For every fixed integer $d\ge2$,
\[
       b_d(N)\sim(d!N)^{1/d}\quad(N\to\infty),\qquad
       m(d,k)\sim\frac{k^d}{d!}\quad(k\to\infty).
\]
The first assertion holds as $N$ runs through all positive integers.
\end{theorem}

The second assertion also concerns the degree-diameter problem for
directed circulants. We take the arcs to be $x\to x+c$, $c\in C$,
with $0\notin C$. Opposite arcs are allowed. A walk of length at most
$d$ from 0 gives a sum of at most $d$ steps, and conversely.
Translation gives the same condition from every vertex. Thus $m(d,k)$
is the maximum order of such a circulant of outdegree $k$ and diameter
at most $d$. Indeed, $m(d,k)\ge k+1$ by taking all nonzero steps
modulo $k+1$. At the maximum we can replace a zero step by an unused
nonzero one without losing any sum of at most $d$ terms.

For comparison, put $L_d=\liminf_{k\to\infty}m(d,k)/k^d$.
Jia and Shen~\cite[Theorem~1]{JS} obtained $L_2\ge1/3$.
Bevan, Erskine and Lewis~\cite[Theorem~10 of the preprint]{BEL}
constructed directed circulants of several fixed diameters.
Madrigal~\cite[Theorems~1.4 and~1.5]{Mad} used finite covers by sums on
distinct indices to improve these bounds. Table~\ref{tab:compare} gives
the comparison for $2\le d\le5$.

\begin{table}[htb]
\centering\small
\caption{Lower bounds for $L_d$ and its value from Theorem~\ref{thm:cyclic}.}
\label{tab:compare}
\smallskip
\begin{tabular}{@{}lcccc@{}}\toprule
 & $d=2$ & $d=3$ & $d=4$ & $d=5$\\ \midrule
Bevan, Erskine and Lewis & $3/8$ & $9/125$ & $13/1296$ & $17/16807$\\
Madrigal & $7/18$ & $7/81$ & $97/6561$ & $310/161051$\\
Theorem~\ref{thm:cyclic} & $1/2$ & $1/6$ & $1/24$ & $1/120$\\ \bottomrule
\end{tabular}
\end{table}

\hd{The method of Davis.}
Cinna Davis, working with OpenAI Codex, proposed a solution of the
two-term problem in comments 2--4 of the discussion of Green's
Problem~33~\cite{DGreen}. Davis~\cite{DStamp} also gave a construction
for the integer postage stamp problem at each fixed order. We use
three parts of Davis's argument. These are the construction of sets
with almost unique sums and few simultaneous differences, the selection
of representations using two levels of labels, and the replacement of
each vertex of a hypergraph by a set of integers. We prove all three
parts below.

Two points arise in passing to a cyclic group of prescribed order.
First, each vertex receives a main label and a mark modulo an
auxiliary integer $Q$. For any fixed set of $d$ main labels, our
selection gives at most one representation per residue by vertices
with these labels and misses only a small proportion of residues.
The number of labels is fixed while $Q$ grows. Thus almost every
residue has the same number of selected representations.

Second, choose a positive integer $P$ with $QP\le N$ and put
$\delta=N-QP$. Regard each selected representation by $d$ marks as
an edge. If the integer sum of its marks is $s+\kappa Q$, where
$0\le s<Q$, its contribution after multiplication by $P$ is
$sP-\kappa\delta$ modulo $N$. We extend the correction proposed by
Davis~\cite[comments 3--4]{DGreen} to the $d$ congruences that
determine $s$ and the class of edges to use. We can then select
an edge before we know $\kappa$.

In Section~\ref{sec:reduction} we pass from a basis of a cyclic group
of order $m$ to a lower bound for $G_k(h)$ by using two residue
classes modulo $2m$. We then
strengthen the cyclic assertion by requiring disjoint representations.
Section~\ref{sec:labels} describes the incidence conditions needed for
these representations. In Section~\ref{sec:sets} we construct labelled
sets for which several differences with a common subtrahend take few
values. Section~\ref{sec:choose} uses these sets to exclude unwanted
incidences. In Section~\ref{sec:lift} we solve the congruences and obtain
an exact integer sum. Section~\ref{sec:finish} covers the exceptional
intervals and counts the elements of the basis.

\section{From Cyclic Bases to Asymptotic Bases}\label{sec:reduction}

We first explain the factor 2 in Theorem~\ref{thm:main}. A set supported
on the residue classes 0 and 1 modulo $2m$, for any positive integer
$m$, needs at least $2m-1$ terms to
reach the residue $2m-1$. If the deleted elements are even, one additional
term can take care of the parity of the integer being represented.

\begin{lemma}\label{lem:deletion}
For all integers $h\ge2$ and $k\ge1$,
\[
                        G_k(h)\ge 2m(h-1,k)-1 .
\]
\end{lemma}

\begin{proof}
We extend the construction of Jia and Shen~\cite[Theorem~3]{JS}.
Put $d=h-1$ and $m=m(d,k)$. Take $C\subseteq\{0,\ldots,m-1\}$ with
$|C|=k$ such that every residue modulo $m$ is a sum of at most $d$
members of $C$. Let
\[
 F=\{2c:c\in C\},\qquad
 T=\{2mi,2mi+1:i\ge1\},\qquad B=F\cup T.
\]
Since each member of $F$ is less than $2m$, we have $|F|=k$ and
$B\setminus F=T$.

Write a sufficiently large integer as $2y+e$, where $e=0$ or $1$.
Choose $0\le j\le d$ and $c_1,\ldots,c_j\in C$ such that
$u=c_1+\cdots+c_j\equiv y\pmod m$. We use $u=0$ if $j=0$. Then
\[
  2y+e=\sum_{i=1}^j 2c_i+(d-j)\,2m+
                \big(2y+e-2u-(d-j)\,2m\big).
\]
The last term is congruent to $e$ modulo $2m$ and is at least $2m$
for large $y$, since $u\le d(m-1)$. It belongs to $T$. The $d-j$
copies of $2m$ bring the total number of summands to $d+1=h$.

For $1\le r<2m-1$, every member of $rT$ is congruent to one of
$0,1,\ldots,r$ modulo $2m$. Conversely, let $x=2mq+a$, where
$0\le a<2m$ and $q\ge2m-1$. Write $q$ as a sum of $2m-1$ positive
integers. Multiply each by $2m$ and add 1 to exactly $a$ of the
resulting summands. This gives $x\in(2m-1)T$. Thus $g(T)=2m-1$.
\end{proof}

\begin{remark}
The order of this particular $T$ was given as $2m$ in the proof of
Jia and Shen~\cite[p.~802]{JS}. The exact value $2m-1$ suffices for the stated bound there.
Indeed, for $0<\eps<1$, take $m>(1-\eps/2)k^2/3$ and then
$k^2>3/\eps$. This gives $2m-1>2(1-\eps)k^2/3$.
The copies of $2m$ in our proof allow fewer than $d$ generators.
\end{remark}

\begin{proof}[Proof of Theorem~\ref{thm:main} assuming Theorem~\ref{thm:cyclic}]
Suppose $g(B)=a\le h$, $|F|=k$ with $F\subseteq B$, and
$g(B\setminus F)<\infty$. By Nash~\cite[Proposition~3]{Nash}, in
the form recalled by Farhi~\cite[Theorem~1.1 and the lines following it]{Farhi},
\begin{align*}
 g(B\setminus F)
 &\le \binom{k+a-1}{k}+\sum_{i=0}^{a-1}(a-i)\binom{k+i-1}{i}\\
 &=\sum_{i=0}^{a-1}(a+1-i)\binom{k+i-1}{i}.
\end{align*}
The equality uses $\sum_{i=0}^{a-1}\binom{k+i-1}{i}=\binom{k+a-1}{k}$.
The last sum in the display increases with $a$. Replacing $a$ by $h$,
we obtain \eqref{eq:upper} since the only term of degree $h-1$ is
$2\binom{k+h-2}{h-1}$.

We have $m(1,k)=k+1$ by taking all nonzero residues modulo $k+1$.
For $d=h-1\ge2$ we apply Theorem~\ref{thm:cyclic}. In both cases,
Lemma~\ref{lem:deletion} and \eqref{eq:upper} give
\[
 \frac{2}{d!}+o(1)
  =\frac{2m(d,k)-1}{k^d}
  \le\frac{G_k(h)}{k^d}
  \le\frac{2}{d!}+O_h(k^{-1}).
\]
This proves the assertion.
\end{proof}

We shall construct the cyclic bases with an additional property. A
representation of a residue by $d$ distinct elements of $A$ is a
$d$-element subset of $A$ with that sum. Several such representations
are \emph{disjoint} if their underlying subsets are pairwise disjoint.
For sets $U,V\subseteq\Z_N$ write $U-V=\{u-v:u\in U,\ v\in V\}$.

\begin{theorem}\label{thm:strong}
Fix integers $d\ge2$ and $\lambda\ge1$. For each sufficiently large $N$
there is a set $A\subseteq\Z_N$ such that every residue has at least
$\lambda$ disjoint representations by $d$ distinct elements of $A$ and
\begin{equation}\label{eq:strong}
   |A|\sim(\lambda d!N)^{1/d},\qquad
   |jA-(d-j)A|=o(N)\quad(1\le j<d)
\end{equation}
as $N\to\infty$.
\end{theorem}

For instance, with $d=3$ and $\lambda=1$, the same set satisfies
$3A=\Z_N$ and $|2A-A|=o(N)$. The small size of the sets of differences
will arise in selecting the representations. The size in
\eqref{eq:strong} is best possible to first order, since
$\binom{|A|}{d}\ge\lambda N$.

\begin{proof}[Proof of Theorem~\ref{thm:cyclic} assuming Theorem~\ref{thm:strong}]
Take $\lambda=1$. The multiset bound in Section~\ref{sec:intro}
gives $b_d(N)\ge(d!N)^{1/d}-(d-1)$, and Theorem~\ref{thm:strong}
gives the matching upper estimate.

To see why the assertion about $m(d,k)$ holds for every large $k$,
fix $0<\eps<1$ and put $N=\fl{(1-\eps)k^d/d!}$. Then $N>k$ for large
$k$, and
\[
             \lim_{k\to\infty} b_d(N)/k=(1-\eps)^{1/d}<1.
\]
Enlarge a minimum basis to $k$ elements. Consequently
\[
   \frac{1-\eps}{d!}\le \liminf_{k\to\infty}\frac{m(d,k)}{k^d}
      \le \limsup_{k\to\infty}\frac{m(d,k)}{k^d}\le\frac1{d!}.
\]
Letting $\eps$ tend to zero gives the result.
\end{proof}

\section{Representations of Nearby Residues}\label{sec:labels}

We describe the finite system used to construct $A$. We assign marks
in $\Z_Q$, for an integer $Q\ge2$, to the vertices of a $d$-uniform hypergraph. An edge is a
$d$-element subset of the vertex set. Its sum is the sum of its marks
modulo $Q$. We will replace a vertex of mark $a$ by a set of integers
lying approximately between $Pa$ and $P(a+1)$, where $P$ is large.
For an integer $m$ and a target in $[mP,(m+1)P)$, we will use one of
the sums of marks
$m-d+1,\ldots,m$. This is why we need to control edges of several
nearby sums together.

For an integer $x$ and $q\ge1$ let $\res{x}{q}$ be the representative
of $x$ modulo $q$ in $\{0,\ldots,q-1\}$. For an integer $w\ge d$, partition
$\{0,\ldots,Q-1\}$ into consecutive intervals of length $w$, starting
at 0, with the last interval possibly shorter. Call an interval a
\emph{color}. The color of an edge is the interval containing the
representative of its sum. A vertex is incident with a color if it
belongs to an edge of that color.

\begin{lemma}\label{lem:marks}
Let $t>d\ge2$, $w\ge d$ be integers and $0<\eta<1$.
For arbitrarily large $Q$ there are a finite vertex set $V$, marks
$a_v\in\{0,\ldots,Q-1\}$ for $v\in V$, and a family of $d$-element
edges with the following properties.
\begin{enumerate}
\item $|V|\le(1+\eta)tQ^{1/d}$ and $2\le |a_v-a_{v'}|\le Q-2$
for all distinct $v,v'\in V$.
\item For each residue $s$, the number of edges with sum $s$ is
either $0$ or $\binom td$. At most $\eta Q$ residues have no edge.
\item The edges of each color are pairwise disjoint. For every edge
$e$, its own color is the only color incident with all its vertices.
\item For $\mathcal M=\{a_v:v\in V\}\subseteq\Z_Q$ we have
$|j\mathcal M-(d-j)\mathcal M|\le\eta Q$ for $1\le j<d$.
\end{enumerate}
\end{lemma}

\begin{figure}[htb]
\centering
\begin{tikzpicture}[x=1cm,y=0.94cm,every node/.style={font=\small}]
\foreach \y/\i in {1/1,0/2,-1/3}{
 \draw[rounded corners=8pt,thick] (-.37,\y-.32) rectangle (4.77,\y+.32);
 \node at (-.83,\y) {$f_{\i}$};
 \fill (0,\y) circle (2.1pt);
 \node[anchor=west] at (.1,\y) {$v_{\i}$};
 \foreach \x in {2.1,3.8} {\draw[fill=white,thick] (\x,\y) circle(2.3pt);}
 \node at (5.90,\y) {$s_{\i}$};
}
\draw[densely dashed,very thick,rounded corners=7pt] (-.18,-1.46) rectangle (.94,1.46);
\node at (.38,1.73) {$e$};
\node at (2.96,1.73) {Outside vertices};
\node at (5.90,1.73) {Outside sum};
\end{tikzpicture}
\caption{The dashed edge $e$ has a different color from the three
horizontal edges. For $d=3$, the outside sums give the pair
$(s_1-s_3,s_2-s_3)$.}\label{fig:three}
\end{figure}
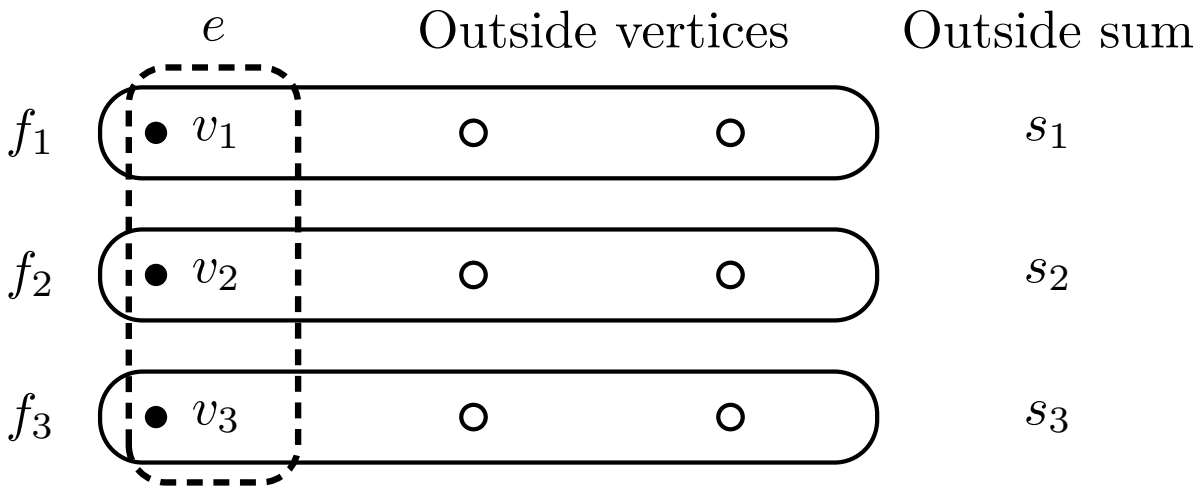

The second condition in (iii) will ensure that certain square matrices
are nonsingular. To see the difficulty in obtaining it, suppose that an
edge $e$ meets three disjoint edges $f_1,f_2,f_3$ of another color as
in Figure~\ref{fig:three}. Once the marks on $e$ have been fixed,
the three sums on the outside vertices must satisfy two difference
conditions. Since the same outside sum occurs in both conditions, we
need to estimate the number of pairs of differences simultaneously.

In general, suppose $r\ge2$ disjoint edges $f_1,\ldots,f_r$ of another
color meet $e$ in nonempty sets of respective sizes $k_1,\ldots,k_r$
and cover $e$. Then $\sum k_j=d$, and $f_j$ has $d-k_j$ vertices
outside $e$. For this purpose we need the following result of
Davis~\cite[Section on sparse simultaneous differences]{DStamp}.
We include a proof in Section~\ref{sec:sets}.

\Needspace{11\baselineskip}
\begin{lemma}[Davis]\label{lem:sim}
Fix integers $d\ge2$ and $T\ge d+1$. Along an unbounded sequence of
integers $R$ there are sets $A_i\subseteq\Z_R$, $1\le i\le T$, of a
common size $n\sim R^{1/d}$, with the following properties.
\begin{enumerate}
\item For any $d$ distinct labels $i_1,\ldots,i_d$, all but $o(R)$
tuples in $\prod_{\nu=1}^d A_{i_\nu}$ are uniquely determined by
their sum within that product.
\item Let $2\le r\le d$, and let $k_1,\ldots,k_r$ be positive integers
with sum $d$. For pairwise disjoint label sets $I_1,\ldots,I_r$
with $|I_j|=d-k_j$, put $S_j=\sum_{i\in I_j} A_i$. Then
\begin{equation}\label{eq:sim}
 \abs{\{(s_1-s_r,\ldots,s_{r-1}-s_r):s_j\in S_j,\ 1\le j\le r\}}
           =o(R^{r-1}).
\end{equation}
\end{enumerate}
\end{lemma}

There are $n^{d(r-1)}\sim R^{r-1}$ choices of the outside elements.
Thus a count of the inputs alone gives no saving in \eqref{eq:sim}.
For $r=2$ we arrange that interchanging two suitably chosen digits
preserves a difference. For $r\ge3$ we make a linear map singular
while keeping every sum on $d$ different labels injective in a
suitable coordinate.

\section{Sums and Differences on Distinct Labels}\label{sec:sets}

In this section we prove Lemma~\ref{lem:sim}. We follow Davis's
construction~\cite{DStamp} for two groups of labels, restricting the
digits at the outset. For three or more groups we give a direct choice
of columns by prescribing the sum in each group.

\subsection{A system of congruences}\label{sec:matrix}

We use the same calculation twice. For uniqueness we take the inputs
in a box slightly smaller than the moduli. For coverage we allow a
slightly larger box. Write $\|x\|_\infty$ for the maximum absolute
coordinate of a vector, and $\|J\|_\infty$ for the maximum absolute
row sum of a matrix. Let $\ee_i$ denote the $i$th coordinate vector
in the space under consideration.

\begin{lemma}\label{lem:box}
Let $W$ be a nonsingular integral $s\times s$ matrix and let
$\Lambda=\diag(m_1,\ldots,m_s)$ have pairwise coprime positive
integer entries on the diagonal. Suppose the $i$th row of $W$ maps
$\Z^s$ onto $\Z_{m_i}$ for every $i$, and
\[
             L=W^{-1}\Lambda W=pI+J
\]
is integral, where $p$ is a positive integer. Put $H=\|J\|_\infty$.
The map $x\mapsto Wx\bmod\Lambda$, with row $i$ reduced modulo
$m_i$, is onto $\prod_i\Z_{m_i}$ and has kernel $L\Z^s$.
In particular, if two integer vectors with the same image have
distance less than $p-H$ in maximum norm, then they coincide.
Every image has a representative in $[-H,p+H]^s$.
\end{lemma}

\begin{proof}
For each row choose an input giving the prescribed residue in that
row. Combine these inputs coordinate by coordinate by the Chinese
remainder theorem. This gives surjectivity. Since $WL=\Lambda W$,
the kernel contains $L\Z^s$. Both subgroups have index
$\prod_i m_i=|\det L|$ in $\Z^s$, so they coincide. Here the index
formula for an integral matrix follows, for example, by reducing it
to triangular form by elementary integer column operations and counting
representatives successively from the last row.

For $z\in\Z^s\setminus\{0\}$,
\[
 \|Lz\|_\infty\ge p\|z\|_\infty-\|Jz\|_\infty
                \ge(p-H)\|z\|_\infty.
\]
This proves uniqueness at the stated distance. For any preimage $x$,
subtract $L\fl{L^{-1}x}$, taking the floor coordinatewise. The result
is $Ly$ with $y\in[0,1)^s$, and belongs to the required box.
\end{proof}

We record a choice of moduli used throughout the proof. Suppose there
are $f$ rows, numbered from 0 to $f-1$, and finitely many nonsingular
integer matrices, each using a specified subset of these rows.
Choose a positive integer $\Delta$ divisible by $f!$ and the absolute
values of their determinants. For positive integers $p\equiv1\pmod\Delta$
put
\begin{equation}\label{eq:mods}
                   m_j=p+j\Delta,\qquad 0\le j<f .
\end{equation}
A prime dividing two moduli must divide $(j-i)\Delta$ for some
$0\le i<j<f$, and hence divides $\Delta$, a contradiction. Each
determinant is a unit modulo every $m_j$, so the row maps are onto.
For the rows used in any one matrix $W$, the corresponding diagonal
matrix $\Lambda$ satisfies
\[
        W^{-1}\Lambda W=pI+W^{-1}\diag(j\Delta)W.
\]
The second term is integral by the adjugate formula and is independent
of $p$. Thus a single integer $H$ works for all the matrices.

In particular, let $v_1,\ldots,v_T\in\Z^d$ be columns, any $d$ of
which are linearly independent. Use \eqref{eq:mods} with $f=d$ for all
the matrices formed by $d$ columns. Identify the row groups with a
cyclic group of order $M=\prod_{j=0}^{d-1}m_j$. For label $i$, take
the points
\begin{equation}\label{eq:linear}
          v_i x\bmod\Lambda,\qquad x\in\Z,\quad 0\le x<p-H.
\end{equation}
For large $p$, every sum on $d$ distinct labels determines its inputs
by Lemma~\ref{lem:box}. Each individual map is injective by fixing the
other $d-1$ inputs. There are $p-H\sim M^{1/d}$ points per label.

We shall also use the fact that finitely many nonzero polynomials
in the same variables over $\Q$ have a common integer point at which
none vanishes. Their product is nonzero. Regarding it as a polynomial
in the last variable, first make one nonzero coefficient nonzero by
induction and then avoid the finitely many roots.

\subsection{Two groups of labels}\label{sec:pair}

For $r=2$ in \eqref{eq:sim}, we have $|I_1|+|I_2|=d$. We need a
construction in which addition on different labels usually determines
the inputs, whereas a sum with both signs has few values. The following
observation of Davis~\cite[Section on sparse signed sums]{DStamp}
explains the choice of two coordinates.

Let $p$ be an odd prime, $r_0=p-1$ and $\omega$ a primitive root
modulo $p$. For $0\le x,y<r_0$, give the two labels the points
\[
          (x,\omega^x),\qquad
          (y,-\omega^{r_0-1-y})\quad\text{in }\Z_{r_0}\times\Z_p .
\]
If $s=\res{x+y}{r_0}$, the second coordinate of the sum is
\begin{equation}\label{eq:primitive}
       \omega^x-\omega^{r_0-1-y}
           =\omega^x(1-\omega^{r_0-1-s})\pmod p .
\end{equation}
Except when $s=r_0-1$, the sum determines $x$ and then $y$.
For the difference, the unordered pair $\{x,r_0-1-y\}$ determines
both the integer $x-y$ and the residue
$\omega^x+\omega^{r_0-1-y}$. We repeat this loss of order in several
positions. The other labels must be accommodated without losing the
ability to recover a sum.

For completeness, a primitive root exists by the following elementary
argument. Let $l$ be the least common multiple of the orders of the
nonzero residues modulo $p$. For each prime power exactly dividing $l$,
a suitable power of some element has this prime power as its order.
The product of these elements has order $l$ since the orders are
pairwise coprime. All $p-1$ nonzero residues are roots of $X^l-1$ over
the field of $p$ elements. Hence $l\ge p-1$. The element of order $l$
has $l$ distinct powers, so $l\le p-1$.

\hd{The positions.}
Fix $d,T$ as in Lemma~\ref{lem:sim} and a positive integer $u$.
For each unordered pair of labels take $u$ blocks, with that pair
designated as the two special labels, one positive and one negative.
All other labels in the block are called ordinary. Form a list of
the $(d-1)$-subsets of the $T-2$ ordinary labels, writing each subset
twice consecutively. Append one more copy of any subset. This list
gives the positions of the block.

Number the positions from 1 to $D$ in block order. Let $C_j$ denote
the subset at position $j$, and $j^+,j^-$ its cyclic successor and
predecessor within the block. Ordinary digits at $j$ affect a prime
coordinate at $j^+$. The repeated subsets let us read two consecutive
special digits without knowing the preceding ordinary digits. The
extra position keeps both readings in the same block without wrapping.

\hd{The coefficients.}
Choose $T-2$ distinct positive integers, called nodes, so that
$a-b$ divides $b$ for any two different nodes $a,b$. Also require one
distinguished node to be divisible by every product of at most $d-1$
nonzero node differences, with repetitions allowed.

Start with 1. At each step adjoin 0 and translate by a positive
multiple of all nonzero differences. Old differences divide the
translation, and the new ones are the old nodes up to sign. Thus the
divisibilities persist. In the last step take a multiple of all the
required products. The translate of 0 is distinguished. For one node
use 1.

At each position $j$ assign the nodes bijectively to the ordinary
labels so that the distinguished node is assigned to a member of
$C_j$. Let $a_{i,j}$ be the node assigned to $i$ and put
\[
                    G_j(X)=\prod_{i\in C_j}(X-a_{i,j}).
\]
For a sum on $d$ labels use the matrix in Table~\ref{tab:matrices}
corresponding to the number of special labels chosen. Omit cases
with too few available labels. For $d=2$ the list $a,\ldots,a^{d-2}$
is empty.

\begin{table}[htb]
\centering
\caption{The column at an ordinary node $a$ at position $j$.}
\label{tab:matrices}
\smallskip
\begin{tabular}{@{}cccc@{}}\toprule
Special labels & Matrix & Size & Column transposed \\ \midrule
0 & $W_0$ & $d$ & $(1,a,\ldots,a^{d-2},G_j(a))$\\
1 & $W_1$ & $d-1$ & $(1,a,\ldots,a^{d-2})$\\
2 & $W_2$ & $d-2$ & $(a,\ldots,a^{d-2})$\\ \bottomrule
\end{tabular}
\end{table}

All three matrices are nonsingular when nonempty. For $W_0$ use
the monicity of $G_j$ to reduce to a Vandermonde matrix. For $W_2$
factor the nonzero node out of each column.

\hd{Claim 1.} For $W=W_0$ or $W_1$, the vector $W^{-1}\ee_1$ is integral.

\begin{proof}
For nodes $a_1,\ldots,a_s$, evaluation at zero in degree at most
$s-1$ has Lagrange weights
\[
                     b_i=\prod_{l\ne i}\frac{-a_l}{a_i-a_l}.
\]
Every factor is integral. These are the required entries for $W_1$.
For $W_0$ the last entry of $W_0(b_1,\ldots,b_d)^{\mathsf T}$ is
$G_j(0)$. In the interpolation formula, the coefficient of $X^{d-1}$
has weights $1/\prod_{l\ne i}(a_i-a_l)$. It vanishes on the first
$d-1$ row polynomials and equals 1 on $G_j$. Hence the required entries
for $W_0$ are
\[
                  b_i-\frac{G_j(0)}{\prod_{l\ne i}(a_i-a_l)}.
\]
The denominator divides the distinguished node, a factor of $G_j(0)$.
\end{proof}

\hd{The moduli and digits.}
With the nodes and their assignments fixed, take a positive common
multiple $K$ of the absolute determinants of all nonempty matrices
in Table~\ref{tab:matrices}. For fixed $u$ and arbitrarily large $X$,
we can take $(d-1)D$ distinct
primes in one interval of length $\sqrt X$ in $[X,2X]$, all in the
same residue class modulo $K$.

Indeed, otherwise each sufficiently large dyadic interval $[X,2X)$
would contain only $O_{d,T,u}(\sqrt X)$ primes, by subdivision into
intervals of length at most $\sqrt X$ and into residue classes. This
would give $\sum_p1/p<\infty$ over the primes, by summing over
$X=2^\nu$. But then the products $\prod_{p\le y}(1-1/p)^{-1}$
would be bounded, since $-\log(1-1/p)\le2/p$. Expansion of the product
shows that it is at least $\sum_{n\le y}1/n$, a contradiction.

At position $j$ denote the primes by $p_j,q_{j,1},\ldots,q_{j,d-2}$.
Put
\[
  r_j=p_j-1,\qquad R_0=\prod_{j=1}^D r_j,\qquad
  M=R_0\prod_{j=1}^D\left(p_j\prod_{l=1}^{d-2}q_{j,l}\right).
\]
No chosen prime divides any $r_j$, since $r_j$ is even and smaller
than twice that odd prime. The $r_j$ need not be coprime to one
another. We use a single coordinate modulo $R_0$ and a separate
coordinate for each prime. Together these specify one element of $\Z_M$.

Let $\mu=\cl{X^{3/4}}$. Each label $i$ uses all integer digit vectors
$(x_1,\ldots,x_D)$ with
\begin{equation}\label{eq:margin}
                   \mu\le x_j<r_j-\mu\quad(1\le j\le D).
\end{equation}
Its coordinate modulo $R_0$ is the integer
$\sum_j x_j\prod_{a<j}r_a$. At each $j$ take a primitive root
$\omega_j$ modulo $p_j$. The remaining coordinates of this element
are given by
\[
\begin{array}{c|cc}
 &\pmod{q_{j,l}}&\pmod{p_j}\\ \hline
 \text{positive special}&0&\omega_j^{x_j}\\
 \text{negative special}&0&-\omega_j^{r_j-1-x_j}\\
 \text{ordinary label }i&a_{i,j}^{\,l}x_j&
            G_{j^-}(a_{i,j^-})x_{j^-}.
\end{array}
\]
The role of a label is fixed throughout a block. The first coordinate
distinguishes the digit vectors. Thus the set for each label has size
$n_0=\prod_j(r_j-2\mu)$. As $X$ tends to infinity with $u$ fixed,
\[
  \frac{n_0^d}{M}
     =\prod_{j=1}^D
       \frac{(r_j-2\mu)^d}{r_jp_j\prod_{l=1}^{d-2}q_{j,l}}\longrightarrow1,
\]
since the primes differ by at most $\sqrt X$ and $D$ is fixed.

\hd{Claim 2.} Each nonempty matrix in Table~\ref{tab:matrices}
determines its input from the row residues, even for digits in the
larger interval $[\mu/2,r_j-\mu/2]$. The row of ones has modulus
$r_j$, the power rows have moduli $q_{j,l}$, and the row of $G_j$
has modulus $p_{j^+}$.

\begin{proof}
The row of ones, when present, is onto. Every other row has a fixed
nonzero entry of magnitude smaller than its prime modulus for large
$X$, so it too is onto. The moduli in this matrix are pairwise coprime,
since only $r_j$ can be composite and no chosen prime divides $r_j$.
Let $\Lambda$ be their diagonal matrix. In
\[
          W^{-1}\Lambda W=p_jI+W^{-1}(\Lambda-p_j I)W
\]
each prime row contributes an integral matrix to the second term by
divisibility by $K$. If the first row is a row of ones, its diagonal
difference is $-1$, and its contribution is integral by Claim~1.
The norm of the second term is $O_{d,T,u}(\sqrt X)=o(\mu)$. The
assertion follows from Lemma~\ref{lem:box}, since two vectors in the
larger box have distance at most $r_j-\mu$.
\end{proof}

\hd{Claim 3.} For any $d$ distinct labels, all but $o(M)$ input tuples
are uniquely determined by their sum as $X\to\infty$ with $u$ fixed.

\begin{proof}
Write $x_{i,j}$ for digit $j$ of the chosen element of label $i$.
The observed coordinate modulo $R_0$ has digits $z_j$ satisfying
\begin{equation}\label{eq:carry}
          \sum_i x_{i,j}+e_j=z_j+r_je_{j+1},\qquad
           0\le z_j<r_j,\quad 0\le e_j\le d-1 .
\end{equation}
Here $e_1=0$, and the bounds on the carries follow by induction.
The last carry is discarded. Only the subscripts $j^+,j^-$ are
cyclic within a block. The carries follow the linear order of all
positions. We process each block knowing its entering carry.

\hd{Case 1. No special label is chosen.}
At position $j$ we know $z_j-e_j$ modulo $r_j$. The power coordinates
and the coordinate modulo $p_{j^+}$ give the remaining observations
for $W_0$. Claim~2 recovers all digits at $j$, and \eqref{eq:carry}
gives the next carry.

\hd{Case 2. Both special labels are chosen.}
Use $W_2$ and the power coordinates to recover the ordinary digits
throughout the block. This step requires no carry and is empty if
$d=2$. Subtract their contributions. At position $j$ the entering
carry now gives the sum of the two special digits modulo $r_j$.
By \eqref{eq:primitive}, the coordinate modulo $p_j$ determines those
digits unless their sum is $r_j-1$ modulo $r_j$. For each first digit
at most one second digit causes this exception. The proportion of
tuples excluded at this position is at most $1/(r_j-2\mu)$.
For each remaining tuple continue by \eqref{eq:carry}.

\hd{Case 3. Exactly one special label is chosen.}
Take the designated consecutive copies $C_j=C_{j+1}$ of the
$d-1$ selected ordinary labels in the list before its last entry
was appended. Put $a=j+1$. The extra entry ensures that $a+1$ is
still in the block. At $p_a$ the ordinary coefficients vanish since
$G_j$ vanishes at the selected nodes. At $p_{a+1}$ the same holds
for $G_{j+1}$. Each of the two special digit maps is injective, so
the special digits at $a$ and $a+1$ are known.

The entering carry $e_a$ may still be unknown. Try each integer
from $0$ to $d-1$, retaining it if the ordinary digits at $a$ can
satisfy the row observations and \eqref{eq:margin}. The true carry is
retained. Claim~2 gives at most one ordinary digit column for each
retained carry. Consider two possibilities $(e,x)$ and $(e',x')$.
After subtracting the known special digit, the observations give
\[
           W_1 x'\equiv W_1x+(e-e')\ee_1\pmod{\Lambda}.
\]
By Claim~1 the column $y=x+(e-e')W_1^{-1}\ee_1$ is integral. Its
distance from $x$ is bounded independently of $X$. By \eqref{eq:margin}
both $y$ and $x'$ are in the larger box of Claim~2 for large $X$.
Consequently $x'=y$. The first row of $W_1$ gives the integer equality
\[
                  \sum_i x'_i+e'=\sum_i x_i+e .
\]
Adding the same special digit on both sides and using
\eqref{eq:carry} shows that the outgoing carry $e_{a+1}$ is the
same for every retained possibility. This argument uses no information
about the earlier digits of the block.

We can now recover the ordinary digits at $a+1$ by $W_1$. At each
later position we know the preceding ordinary digits. Subtract their
contribution modulo $p_j$ to recover the special digit, then use $W_1$
and \eqref{eq:carry}. On reaching the end of the block, save the
outgoing carry. The last ordinary digits give the contribution at
the first prime coordinate of the block. Starting again with the
original entering carry, we recover the prefix through position $a$.

The only exceptions occur in Case 2. Their total proportion is at
most $\sum_j 1/(r_j-2\mu)=o(1)$. If one tuple avoids these exceptions,
any competing tuple starts with the same carry. In Case 2 the recovered
ordinary digits and entering carry force the same sum of special
digits modulo $r_j$, so the competitor cannot be exceptional there
either. Applying the three cases in block order proves uniqueness
among all tuples.
\end{proof}

For a signed sum on $d$ different labels with both signs present,
choose two labels with opposite signs. In each of the $u$ blocks
assigned to this pair, write $x,y$ for the digits at position $j$ of
the positive and negative special labels, respectively. Up to a common
sign, their contributions at this position are
\[
    x-y=x+(r_j-1-y)-(r_j-1),\qquad \omega_j^x+\omega_j^{r_j-1-y}.
\]
The unordered pair $\{x,r_j-1-y\}$ determines both. These digits affect
no other prime coordinate. The identity for $x-y$ is over the integers,
so interchanging the pair preserves the whole coordinate modulo $R_0$.

The interval in \eqref{eq:margin} is closed under $x\mapsto r_j-1-x$.
Writing $l_j=r_j-2\mu$, we have at most $\binom{l_j+1}{2}$ possibilities
in place of $l_j^2$. The ratio is at most $3/4$ for $l_j\ge2$.
Use just one position in each of the $u$ blocks of the pair.
These positions involve independent digit choices. Keeping all other
digits ordered, we obtain at most $(3/4)^u n_0^d$ signed sums. Let $u$ increase and for each $u$ choose $X$ sufficiently
large that $|n_0^d/M-1|$ and the exceptional proportion in Claim~3 are
both less than $1/u$. This gives the two assertions of
Lemma~\ref{lem:sim} for $r=2$.

\subsection{Three or more groups of labels}\label{sec:several}

Fix $r\ge3$, $k_1,\ldots,k_r$ and $I_1,\ldots,I_r$ as in
Lemma~\ref{lem:sim}(ii). We use Davis's idea~\cite{DStamp} of making
all the groups span a common nonzero vector. We can require that this
vector be the sum of the columns in each group.

\hd{Claim 4.} There exist columns $v_1,\ldots,v_T\in\Z^d$ such that
every $d$ of them are independent and
\begin{equation}\label{eq:columns}
              \sum_{i\in I_j}v_i=\ee_1\qquad(1\le j\le r).
\end{equation}

\begin{proof}
For $j\ne l$ the disjointness of the groups gives
\[
     |I_j\cup I_l|=2d-k_j-k_l\ge d+1,
\]
since at least one other part is nonempty. Solve \eqref{eq:columns}
for one column of each group and leave the other columns free. Fix
any $d$ selected labels. They contain at most one complete group.

If there is no complete group, give the selected columns the vectors
of a basis and use an unselected column in each group to meet its
equation. If there is a complete group, set aside one of its columns.
Give the other $d-1$ selected columns $\ee_2,\ldots,\ee_d$, and
determine the column set aside by \eqref{eq:columns}. Its first
coordinate is 1. Again the remaining equations can be met with
unselected columns. Thus for every selection its determinant is a
nonzero polynomial in the free entries. The polynomial observation
in Section~\ref{sec:matrix} proves the claim.
\end{proof}

Use \eqref{eq:linear} for these columns and denote the block order
by $M'$. For inputs $0\le x_i<p-H$ put
$y_j=\sum_{i\in I_j}v_ix_i$. Choose $i_0\in I_r$. By \eqref{eq:columns},
\[
       y_j-x_{i_0}\ee_1=\sum_{i\in I_j}v_i(x_i-x_{i_0})
                            \qquad(1\le j\le r).
\]
Thus the differences $y_j-y_r$ are determined by the integers
$x_i-x_{i_0}$ with $i\in\bigcup_j I_j$ and $i\ne i_0$.
There are $\sum_j|I_j|-1=d(r-1)-1$ of these integers, each of
absolute value less than $p$. Reduction modulo the row moduli can
only decrease the number of possibilities. Since $M'\sim p^d$, the
number of simultaneous differences is at most
\[
              (2p-1)^{d(r-1)-1}=o\big((M')^{r-1}\big).
\]
By \eqref{eq:linear}, each positive sum on $d$ different labels still
determines all its inputs.

\begin{proof}[Completion of the proof of Lemma~\ref{lem:sim}]
Use the block of Section~\ref{sec:pair} and one linear block from
Section~\ref{sec:several} for each choice with $r\ge3$ in part (ii). There are only finitely many blocks
for fixed $d,T$. Denote their orders by $M_1,\ldots,M_b$, and their
respective sizes per label by $n_1,\ldots,n_b$. For each label take
independent choices of its elements $z_l\in\{0,\ldots,M_l-1\}$ in
the blocks and form
\[
        \sum_{l=1}^{b} z_l\prod_{i<l} M_i
                   \pmod R,\qquad R=\prod_{l=1}^{b}M_l .
\]
These are mixed radix digits, so $n=\prod_l n_l\sim R^{1/d}$ as all
the block orders tend to infinity.

For a positive sum, read the lowest block first. When its inputs are
uniquely determined, the integer sum of its representatives determines
the carry into the second block. Continue in the same way. The sum of
the exceptional proportions is $o(1)$, proving (i).

For a specified difference pattern choose the block $l$ giving its
saving. Fix all inputs in every other block. Each of the $r-1$
differences in block $l$ has magnitude less than $dM_l$ before
reduction, hence at most $2d+1$ integer lifts per residue. These
integer differences and the fixed inputs determine the differences
modulo $R$. Since there are $d(r-1)$ inputs in each other block, the number of
possibilities is at most
\[
   (2d+1)^{r-1}o(M_l^{r-1})\prod_{i\ne l} n_i^{d(r-1)}
        =o(R^{r-1}).
\]
This proves (ii), including the case of block orders having common
factors.
\end{proof}

\section{Choosing the Representations}\label{sec:choose}

In proving Lemma~\ref{lem:marks} we use the two levels of labels
of Davis~\cite{DStamp}. The first level allows us to
apply Lemma~\ref{lem:sim} to \emph{disjoint} sets of labels. Working
modulo $Q$ gives a uniform upper bound $\binom td$ for the number of
edges at each sum. The total number of edges will be close to
$Q\binom td$, so few sums can fall below this bound.

\subsection{The two levels of labels}

Fix $d,t,w$ as in Lemma~\ref{lem:marks}. For the main labels
$i=1,\ldots,t$ apply \eqref{eq:linear} to the Vandermonde columns
$(1,i,\ldots,i^{d-1})^{\mathsf T}$. Denote the modulus by $Q_0$ and
the elements at label $i$ by $y_{i,c}$, $1\le c\le m_0$, where
$m_0\sim Q_0^{1/d}$. For any $d$ distinct main labels their sum
determines the $d$ choices of $c$.

Call $\gamma=(i,c)$ an auxiliary label. For fixed $Q_0$, apply
Lemma~\ref{lem:sim} to these $T=tm_0$ labels to obtain sets
$A_\gamma\subseteq\Z_R$ of size $n\sim R^{1/d}$. Put $Q=Q_0R$.
The vertices are the pairs $v=(\gamma,x)$ with $x\in A_\gamma$.
An edge consists of $d$ vertices of distinct main labels such that
their $x$-sum is uniquely represented in the product specified by
their auxiliary labels. This defines the edges before any random
choices are made.

Choose a uniform unit $U$ modulo $Q_0$, uniform translations $b_i$ in
$\Z_{Q_0}$ and uniform translations $z_\gamma$ in $\Z_R$, all
independently. For $v=((i,c),x)$ give $v$ the mark
\begin{equation}\label{eq:mark}
     a_v=\res{U y_{i,c}+b_i}{Q_0}+Q_0\res{x+z_{(i,c)}}R.
\end{equation}
We refer to the two residues on the right as the lower and upper
digits, respectively.

Given the sum modulo $Q$ and the main labels, reduce modulo $Q_0$,
subtract the corresponding $b_i$ and multiply by $U^{-1}$. We recover
the auxiliary labels. Subtract the integer sum of the lower digits
before dividing by $Q_0$. This accounts for the carry. The remaining
residue modulo $R$ determines the sum of the $x$'s after subtracting
the translations $z_\gamma$. Thus there is at most one edge for
each choice of main labels at each residue.

Let $V_0$ and $E_0$ denote the initial sets of vertices and edges,
and put $C=\binom td$. For each choice of $d$ main labels there are $m_0^d$
choices of auxiliary labels, each giving $n^d-o(R)$ edges by
Lemma~\ref{lem:sim}(i). Hence the initial vertex and edge counts are
\begin{equation}\label{eq:counts}
     |V_0|=tm_0n\sim tQ^{1/d},\qquad |E_0|\sim CQ.
\end{equation}
These estimates and the estimates below are taken in an iterated
limit. For a nonnegative error $E(Q_0,R)$, the notation $E=o(1)$
in this section means
\[
               \lim_{Q_0\to\infty}\limsup_{R\to\infty} E(Q_0,R)=0
\]
along the available moduli. Thus we choose $Q_0$ first, then $R$
for that $Q_0$. For example, $|E_0|/(CQ)$ tends to $m_0^d/Q_0$
for fixed $Q_0$, and $m_0^d/Q_0\to1$.
Table~\ref{tab:notation} summarizes the two levels of labels and the
parameters used in passing to the group of order $N$.

\begin{table}[htb]
\centering\small
\caption{Notation for the selection and the passage to $\Z_N$.}
\label{tab:notation}
\smallskip
\begin{tabular}{@{}l p{.70\linewidth}@{}}
\toprule
Symbol & Meaning\\ \midrule
$d,\lambda$ & Number of summands and required disjoint representations\\
$t,C$ & Number of main labels and number $\binom td$ of choices of $d$ labels\\
$Q_0,m_0$ & Lower digit modulus and number of choices per main label\\
$R,n$ & Upper digit modulus and size of each $A_\gamma$\\
$Q,w$ & Mark modulus $Q_0R$ and length of a color, except possibly the last\\
$a_v,\mathcal M$ & Mark of vertex $v$ and set of retained marks modulo $Q$\\
$N,P,\delta$ & Prescribed order, interval length and remainder $N-QP$\\
$s,\kappa$ & Residue of an edge sum and quotient in $\sum_{v\in e}a_v=s+\kappa Q$\\
$g,\ell$ & Number $C/\lambda$ of classes per occupied residue and class index\\
$b,f$ & Number of colors after adjoining empty colors and number $db+1$ of rows\\
$m_j,\rho_j(x)$ & Row modulus and residue solving $(P/m_j)\rho_j(x)\equiv x\pmod{m_j}$\\
$q,r_v$ & Digit base and digit at vertex $v$\\
$U_v,X_v,O_v(r_v)$ & Matrix, input column and column of offsets at $v$\\
$W_e$ & Square matrix for edge $e$ after its slot row is deleted\\
$X,\Lambda$ & Stacked input column and diagonal matrix of retained moduli\\
$L,Y$ & Matrix $W_e^{-1}\Lambda W_e$ and vector $L^{-1}X$\\
\bottomrule
\end{tabular}
\end{table}

\subsection{Separating the auxiliary labels}

Delete every edge sharing an auxiliary label with a different edge
of the same color. Fix an original edge $e$. The difference of the
two sums modulo $Q$ must be represented by some integer $\alpha$
with $|\alpha|<w$. There are $O_{d,t}(m_0^{d-1})$ choices for the
other list of auxiliary labels, since one member is prescribed.
We estimate the probability for each list using only the lower digits.

If the two sets of main labels differ, some $b_i$ occurs once in the
difference. Thus the probability of a permitted difference modulo
$Q_0$ is at most $(2w-1)/Q_0$. If the main labels agree, $\alpha=0$
would give the same sum modulo the full modulus $Q$, and hence the
same edge. For $\alpha\ne0$ let $D_0$ be the difference of the two
sums of the $y_{i,c}$. We need
\[
                       \alpha U^{-1}\equiv D_0\pmod{Q_0}.
\]
There are at most $\gcd(\alpha,Q_0)\le|\alpha|$ solutions for
$U^{-1}$. Let $\varphi(q)$ denote the number of units modulo $q$.
The probability that $e$ is deleted is therefore
\[
              O_{d,t,w}\left(\frac{m_0^{d-1}}{\varphi(Q_0)}\right)=o(1).
\]
Indeed, if $p_1<\cdots<p_l$ are the distinct prime divisors of $Q_0$,
then $p_i\ge i+1$ and
\[
      \frac{Q_0}{\varphi(Q_0)}
        =\prod_{i=1}^l\frac{p_i}{p_i-1}
        \le \prod_{i=1}^l\frac{i+1}{i}
        =l+1\le1+\log_2 Q_0.
\]
The bound already allows all choices of the upper digits.

\subsection{Excluding another color at all vertices of an edge}

After the first deletion, edges of the same color have disjoint
auxiliary label sets. Suppose some other color is incident with all
vertices of a remaining edge $e$. Let $f_1,\ldots,f_r$ be the edges
of that color meeting $e$, and put $D_j=e\cap f_j$. These sets
partition $e$. We have $r\ge2$, since an edge containing $e$ is $e$.
Write $k_j=|D_j|$ and let $I_j$ be the set of auxiliary labels of
$f_j\setminus e$. The $I_j$ are pairwise disjoint, and none contains
a label of $e$. To see the latter assertion, each vertex of $e$ occurs
in one of the $f_j$, and no auxiliary label can occur twice among
all the vertices of these edges.

Fix an original edge $e$, such a partition, the lists $I_j$ and
integers $\alpha_j$ with $|\alpha_j|<w$ giving the differences of
the sums of $f_j$ and $f_r$, for $j<r$. We bound the probability of
the resulting congruences on the original probability space. In
particular we do not condition on which edges survived the first
deletion.

Condition on $U$, all $b_i$ and the $z_\gamma$ belonging to $e$.
Let $c_j$ be the sum of the full marks on $D_j$ and the lower
digits of the labels in $I_j$. This is known. Write
$Z_j=\sum_{\gamma\in I_j}z_\gamma$ and $S_j=\sum_{\gamma\in I_j}A_\gamma$.
For some $s_j\in S_j$ the sum of $f_j$ must be
$c_j+Q_0(Z_j+s_j)$ modulo $Q$. Hence $Q_0$ divides
$\alpha_j-c_j+c_r$ for $j<r$, and
\[
       (Z_j-Z_r)_{j<r}
         =\left(\frac{\alpha_j-c_j+c_r}{Q_0}\right)_{j<r}
              -(s_j-s_r)_{j<r}\qquad\text{in }\Z_R^{\,r-1}.
\]
The $Z_j$ are independent and uniform in $\Z_R$, since the $I_j$ are
nonempty, disjoint and avoid the labels of $e$. Even after fixing
$Z_r$, the vector on the left is uniform. If any divisibility
condition fails, the probability is zero. Otherwise the probability
is at most
\[
       \frac{\abs{\{(s_j-s_r)_{j<r}:s_i\in S_i,\ 1\le i\le r\}}}
            {R^{r-1}} .
\]
This bound includes all choices of the outside vertices. The conditioned
values affect only a translation of the set in the numerator.

For fixed $d,t,w,Q_0$ there are boundedly many partitions, lists and
differences for each $e$, independently of $R$. In particular, the
maximum of the displayed ratios over the possible label lists tends
to zero by \eqref{eq:sim}. The resulting probability bound is uniform
in $e$, although $|E_0|$ grows with $R$. Delete every edge with the
stated obstruction. Summing over the original edges gives expected
loss $o(Q)$ as $R\to\infty$ for fixed $Q_0$.

\subsection{Separation of the marks and the final choice}

Discard every vertex with a different vertex at circular distance at
most 1 in the marks, and all incident edges. For a fixed vertex and a
vertex with a different main label, the probability of this event
for the pair is $3/Q$, by \eqref{eq:mark} conditional on $U$. Summing
over these vertices gives $O_t(m_0 n/Q)$. For the same main label and a
different auxiliary label, the lower digits are different. Their
difference must be $1$ or $-1$ modulo $Q_0$. The unit calculation above
gives a total probability at most $2m_0/\varphi(Q_0)$. This counts all $n$
vertices of each auxiliary label in a single event.
For the same auxiliary label, different upper digits give circular distance at least
$Q_0$. Thus the expected number of discarded vertices is $o(|V_0|)$.
Each is contained in at most $|V_0|^{d-1}$ edges, so the expected
number of edges lost here is $o(Q)$ by \eqref{eq:counts}.

Let $D$ count all edges deleted in the three steps. We have
$\mathbb E D=o(Q)$. Choose a realization with $D\le\mathbb E D$,
and let $c(s)$ count the remaining edges at residue $s$. Initially
at most $C$ edges had each sum. Hence
\[
 \abs{\{s:c(s)<C\}}\le\sum_{s\in\Z_Q}(C-c(s))
                       =CQ-|E_0|+D=o(Q).
\]
Remove all edges at these deficient residues. Removing edges preserves
both incidence conditions. For the choices of parameters specified
after \eqref{eq:counts}, we obtain (i)--(iii) of Lemma~\ref{lem:marks}.

Finally, fix $1\le j<d$ and consider $j\mathcal M-(d-j)\mathcal M$.
For a fixed ordered list of $d$ distinct auxiliary labels, the lower
digits and the translations are fixed. By Lemma~\ref{lem:sim}(ii)
with $r=2$, their signed upper sums take $o(R)$ values. For fixed
$Q_0$ there are only finitely many lists, so these sums give $o(Q)$
residues in total. The number of tuples with a repeated auxiliary
label is at most
\[
       \binom d2 (tm_0)^{d-1} n^d=O_{d,t}(Q/m_0).
\]
Choosing $Q_0$ and then $R$ sufficiently large proves (iv)
simultaneously for all $j$. This completes the proof of
Lemma~\ref{lem:marks}.\qed

\section{Passage to a Prescribed Cyclic Group}\label{sec:lift}

Fix $d,\lambda$ as in Theorem~\ref{thm:strong}. Choose $t>d$ to be a
multiple of $\lambda d!$. Then $\lambda$ divides $\binom td$.
Fix $w\ge d$ and $0<\eta<1$, and take a system as in
Lemma~\ref{lem:marks}. Call a residue \emph{occupied} if it is the
sum of an edge. Put
\[
                         g=\frac1\lambda\binom td .
\]
At each occupied residue partition its edges into $g$ classes of
$\lambda$ edges each, numbered $0,\ldots,g-1$. Call this number the
\emph{slot} of an edge. The same slot numbers are used at each occupied
residue. Give the vertices of each edge a fixed ordering.

Call $m\in\{0,\ldots,Q-1\}$ \emph{good} if the $d$ integers
$m-d+1,\ldots,m$ are nonnegative, occupied and in one color. We first
cover the intervals with good indices. The construction follows the
integer lifting argument of Davis~\cite[Section on covering a good block]{DStamp}.
We will specify how to modify that argument when the sum of the
marks is taken modulo $Q$.

\Needspace{12\baselineskip}
\begin{lemma}\label{lem:lift}
For the fixed system above and each sufficiently large integer $N$,
there are a positive integer $P$ and finite sets $B_v\subseteq\Z$,
$v\in V$, such that, as $N\to\infty$,
\begin{enumerate}
\item $QP\le N$ and $N-QP=o(P)$,
\item $|B_v|\le(1+o(1))(P/g)^{1/d}$, and every $y\in B_v$ satisfies
\[
                  a_v-o(1)\le y/P\le a_v+1+o(1),
\]
\item for every good $m$ and every integer $S\in[mP,(m+1)P)$, there
are $\lambda$ pairwise disjoint edges $e$ such that
$S\equiv\sum_{v\in e}y_v\pmod N$ for suitable $y_v\in B_v$.
\end{enumerate}
\end{lemma}

We prove Lemma~\ref{lem:lift} in the following three steps. Each
vertex will be given a column of integer variables and one additional
digit. For the color containing $m-d+1,\ldots,m$, one row determines
the slot and the $d$ digits. Another $d-1$ rows determine which of
these $d$ sums of marks to use. The other rows must be solvable for
every edge selected in this way.

\subsection{The vertex matrices}

Let $b_0=\cl{Q/w}$ be the number of colors. Choose an integer $b$
with $b-1\ge db_0$, and adjoin $b-b_0$ empty colors. Use
$f=db+1$ rows, one \emph{slot row} and $d-1$ \emph{position rows}
for each of the $b$ colors, and one last row.

For each $v$ let $U_v$ be an $f\times b$ integer matrix acting on
$X_v=(T_v,Z_{v,1},\ldots,Z_{v,b-1})^{\mathsf T}$. For a
color incident with $v$, there is just one edge of this color through
$v$ by Lemma~\ref{lem:marks}(iii). Make the slot row zero. Make the
$i$th position row read $T_v$ if $v$ is the $i$th vertex of this edge
and zero otherwise, for $1\le i<d$. Leave the entries for all
nonincident colors free. Choose the last row so that the sum of all
rows of $U_vX_v$ is $T_v$.

For an ordered edge $e=(v_1,\ldots,v_d)$ form the matrix
$[U_{v_1}\ \cdots\ U_{v_d}]$ and delete the slot row of its color.
Write $W_e$ for the resulting $db\times db$ matrix.

\hd{Claim 5.} The free entries can be chosen as integers so that
every $W_e$ is nonsingular.

\begin{proof}
Fix an edge $e$. In $W_e$ replace the last row by the sum of all
the retained rows. Since the deleted row was zero on this edge, the
new row reads $\sum_{i=1}^d T_{v_i}$. The $d-1$ position rows of
its color read $T_{v_1},\ldots,T_{v_{d-1}}$. Thus these $d$ rows
determine the $d$ first coordinates.

There are $d(b-1)$ remaining rows and as many $Z$ columns. For each
other original color, at least one vertex of $e$ is not incident with
that color by Lemma~\ref{lem:marks}(iii). Each of its rows therefore
has at least $b-1$ free $Z$ entries. Assign these rows different
free columns, one row at a time. This is possible since there are
$d(b_0-1)<b-1$ such rows. The adjoined colors have all entries free
and can use the remaining columns. Setting each assigned entry to 1
and all other free entries in these rows to 0 gives a permutation
matrix on the $Z$ columns.

This choice proves that $\det W_e$ is a nonzero polynomial in the
free entries. The polynomial observation in Section~\ref{sec:matrix}
gives one integral choice for all the edges.
\end{proof}

\subsection{The integers assigned to a vertex}

Use \eqref{eq:mods} for these matrices and the $f$ rows, retaining
the original row numbers when a slot row is deleted. Write
\[
                P=P(p)=\prod_{j=0}^{f-1}(p+j\Delta).
\]
For a prescribed $N$ take the largest positive $p\equiv1\pmod\Delta$
with $QP(p)\le N$. As $N\to\infty$, we have $p\to\infty$. Consecutive
products have ratio $P(p+\Delta)/P(p)=(p+f\Delta)/p$. Hence
\begin{equation}\label{eq:gap}
                N=QP+\delta,\qquad
                0\le\frac{\delta}{P}<\frac{Qf\Delta}{p}.
\end{equation}
All constants in this section may depend on the fixed system. In
particular, \eqref{eq:gap} proves Lemma~\ref{lem:lift}(i).

For any integer $x$ let $\rho_j(x)$ be the unique integer in
$[0,m_j)$ satisfying
\begin{equation}\label{eq:rho}
                   (P/m_j)\rho_j(x)\equiv x\pmod{m_j}.
\end{equation}
It exists since the row moduli are pairwise coprime. Put
\[
                  q=\cl{\left(\frac{\max_j m_j}{g}\right)^{1/d}}.
\]
Each vertex $v$ has a digit $r_v\in\{0,\ldots,q-1\}$. We define
an integral column $O_v(r_v)$ of $f$ offsets before any target is
chosen.

Consider one color, with slot row $a$ and position rows
$c_1,\ldots,c_{d-1}$. For an edge $e=(v_1,\ldots,v_d)$ of this
color, let $s$ be its sum in $\{0,\ldots,Q-1\}$ and $\ell$ its
slot. Define $\kappa$ by
\[
                   \sum_{i=1}^d a_{v_i}=s+\kappa Q,
                    \qquad 0\le\kappa\le d-1.
\]
After multiplication by $P$ the right side is
$sP+\kappa N-\kappa\delta$. We compensate for $-\kappa\delta$ in
all the rows of this color. This extends the two corrections of
Davis~\cite[comments 3--4]{DGreen} to one slot row and $d-1$ position rows.

In the slot row use
\begin{equation}\label{eq:slot}
 (O_{v_i}(r_{v_i}))_a=
 \begin{cases}
        q^{i-1}r_{v_i},&1\le i<d,\\
        q^{d-1}r_{v_d}+\ell q^d+\rho_a(\kappa\delta),& i=d.
 \end{cases}
\end{equation}
In position row $c_i$, $1\le i<d$, give $v_d$ the offset
$\rho_{c_i}(\kappa\delta)$ and all the other vertices of $e$ offset
zero. The edges of a color are disjoint, so these rules are consistent
at each vertex. Use zero offsets for all nonincident colors and choose
the last offset so that all entries of $O_v(r_v)$ sum to zero.
Each incident color specifies its own offsets using the same digit
$r_v$. They are all fixed functions of this digit. Each offset is
$O(p)$, since $gq^d=O(p)$ and the number of rows is fixed.

For a positive integer $H$ to be chosen independently of $N$, take
all integer inputs $X_v\in[-H,p+H]^b$ and all $q$ choices of $r_v$.
Let $B_v$ consist of the integers
\begin{equation}\label{eq:L}
     L_v(X_v,r_v)=Pa_v+\sum_{j=0}^{f-1}
               \frac{P}{m_j}\big(U_vX_v+O_v(r_v)\big)_j.
\end{equation}
The entries inside the sum are signed integers, with no modular
reduction. They are $O(p)$ and sum to $T_v$. For each fixed $H$,
using $1/m_j=1/p+O(p^{-2})$, we get
\begin{align}
 \frac{L_v(X_v,r_v)}P
    &=a_v+\frac{T_v}{p}+O(1/p),\label{eq:loc}\\
 |B_v|&\le q(p+2H+1)^b\sim(P/g)^{1/d}.\label{eq:cost}
\end{align}
The equivalence in \eqref{eq:cost} follows from $P\sim p^{db+1}$ and
$q\sim(p/g)^{1/d}$. Together with \eqref{eq:loc} it proves part (ii)
once we show that a fixed $H$ suffices.

\subsection{Solving for a target}

Fix a good $m$ and an integer $mP\le S<(m+1)P$. We know the color
containing $m-d+1,\ldots,m$, hence its rows $a,c_1,\ldots,c_{d-1}$.
For large $N$, $q\ge2$. Since $\rho_a(S)<m_a\le gq^d$, division
by $q^d$ and expansion of the
remainder in base $q$ give
\begin{equation}\label{eq:choose}
   \rho_a(S)=\ell q^d+\sum_{i=1}^d q^{i-1}r_i,\qquad
          0\le\ell<g,\quad 0\le r_i<q .
\end{equation}
For $i<d$ let $u_i=\rho_{c_i}(S)/m_{c_i}$ and put
\begin{equation}\label{eq:s}
                    s=\fl{S/P-\sum_{i=1}^{d-1}u_i}.
\end{equation}
Since $0\le u_i<1$, we have $m-d+1\le s\le m$. Thus $s$ is
occupied and has the specified color.

Take any one of the $\lambda$ edges of sum $s$ and slot $\ell$.
Write it as $e=(v_1,\ldots,v_d)$, and set $r_{v_i}=r_i$.
We now know $\kappa$ and all offsets, including those at the other
colors incident with these vertices. Set $O=\sum_i O_{v_i}(r_i)$.
Equations~\eqref{eq:slot} and~\eqref{eq:choose} give
\[
        O_a=\rho_a(S)+\rho_a(\kappa\delta)
                  \equiv\rho_a(S+\kappa\delta)\pmod{m_a}.
\]
In each position row we likewise have
\begin{equation}\label{eq:pos}
    \rho_{c_i}(S+\kappa\delta)-O_{c_i}
                   \equiv\rho_{c_i}(S)\pmod{m_{c_i}}.
\end{equation}
This is the reason for correcting the position rows as well as the
slot row. The choice of $s$ in \eqref{eq:s} is valid for every value
of $\kappa$.

Stack the columns $X_{v_i}$ into one column $X$, put $W=W_e$, and
let $\Lambda$ be the diagonal matrix of the retained moduli. First
solve, without the box restriction,
\begin{equation}\label{eq:system}
        (WX)_j\equiv\rho_j(S+\kappa\delta)-O_j\pmod{m_j}
                                    \qquad(j\ne a).
\end{equation}
Lemma~\ref{lem:box} gives an integral solution. Write $L_{v_i}$ for
the values in \eqref{eq:L}. In reducing their sum modulo $m_j$, only
row $j$ contributes. By the slot equation, \eqref{eq:rho} and
\eqref{eq:system}, we obtain
\begin{equation}\label{eq:modP}
        \sum_{i=1}^d L_{v_i}\equiv S+\kappa\delta
                            \equiv S+\kappa N\pmod P .
\end{equation}
We need equality with $S+\kappa N$ over the integers. To obtain it
we now choose a suitable representative of the solution just found.

Put $L=W^{-1}\Lambda W=pI+J$ and $Y=L^{-1}X$. The matrix $J$ is a
fixed integral matrix by \eqref{eq:mods}. Adding $Lz$ to $X$ for any
integer vector $z$ preserves \eqref{eq:system} and adds $z$ to $Y$.
Thus the fractional part of every coordinate of $Y$ is fixed. We
can choose the integer parts independently. Each such choice gives
an integral $X$, since $L$ is integral.

Let $Y_i$ denote the first coordinate in the $i$th block of $Y$.
Since $WY=\Lambda^{-1}WX$, the position rows and \eqref{eq:pos} give
\[
          Y_i=(WX)_{c_i}/m_{c_i}\equiv u_i\pmod1
                        \qquad(1\le i<d).
\]
Set $Y_i=u_i$ for $i<d$. The sum of the rows of $WY$ is
$\sum_iY_i$ by the choice of the last row. Since the linear part of
the slot row vanishes on $e$, \eqref{eq:L} gives the exact identity
\begin{equation}\label{eq:int}
 \frac1P\sum_{i=1}^d L_{v_i}
     =s+\kappa Q+\sum_{i=1}^dY_i+E,\qquad
                  E=\sum_{j=0}^{f-1}\frac{O_j}{m_j}.
\end{equation}
The offsets sum to zero. Since each is $O(p)$, we have
\[
          E=\sum_{j=0}^{f-1}O_j\left(\frac1{m_j}-\frac1p\right)=O(1/p).
\]

Put all coordinates of $Y$ other than the $d$ first coordinates
of the blocks in $[0,1)$. For this solution, let
\[
              \nu=\frac{\sum_i L_{v_i}-S-\kappa N}{P}.
\]
By \eqref{eq:modP}, $\nu$ is an integer. Subtract $\nu$ from $Y_d$,
leaving all other coordinates unchanged. By \eqref{eq:int} this
subtracts exactly $\nu P$ from the integer sum. The resulting coordinate is
\begin{equation}\label{eq:last}
          Y_d=\frac SP-s-\sum_{i=1}^{d-1}u_i-E+\frac{\kappa\delta}P .
\end{equation}
By \eqref{eq:s} the first three terms on the right of \eqref{eq:last}
have sum in $[0,1)$.
By \eqref{eq:gap} and the estimate for $E$, the last two have sum
$O(1/p)$. Thus for some constant $C_1$ we have
$-C_1/p\le Y_d\le1+C_1/p$. This is where the extra space at both
ends of the input interval is needed.

For each edge $e$, let $\Lambda_e$ be the diagonal matrix of all
row moduli except its slot modulus. For large $p$ we have
$\|Y\|_\infty\le2$. As $X=pY+JY$, every coordinate of $X$ lies
in $[-H,p+H]$ if
\[
              H\ge C_1+2\max_e\|W_e^{-1}\Lambda_e W_e-pI\|_\infty .
\]
The matrices in the maximum are independent of $p$ by \eqref{eq:mods}.
The bounds for $E$ and $\delta/P$ are uniform in the target, the
digits and the edge, so we can fix one integer $H$ before choosing
any target. Substitution in \eqref{eq:int} now gives
\[
          \sum_{i=1}^d L_{v_i}
             = S+\kappa(QP+\delta)=S+\kappa N .
\]
This works for all $\lambda$ edges of sum $s$ and slot $\ell$.
They are pairwise disjoint by Lemma~\ref{lem:marks}(iii). This proves
part (iii) and completes the proof of Lemma~\ref{lem:lift}.\qed

\section{Completion of the Cyclic Basis}\label{sec:finish}

\begin{proof}[Proof of Theorem~\ref{thm:strong}]
We use the system chosen in Section~\ref{sec:lift}. Reduce all the sets
$B_v$ of Lemma~\ref{lem:lift} modulo $N$ and let $A_0$ be their union.
For two different vertices $v,v'$, Lemma~\ref{lem:marks}(i) gives
$2\le |a_v-a_{v'}|\le Q-2$. By Lemma~\ref{lem:lift}(ii), if
$y\in B_v$ and $y'\in B_{v'}$, then
\[
          1-o(1)\le |y-y'|/P\le Q-1+o(1)< N/P
\]
for all large $N$. Thus different vertices give disjoint sets modulo
$N$. For a good $m$, the $\lambda$ disjoint edges in
Lemma~\ref{lem:lift}(iii) now give $\lambda$ disjoint representations
by $d$ distinct elements of $A_0$.

\hd{The exceptional intervals.}
Take the intervals $[mP,(m+1)P)$ for all indices $m$ that are
not good. If $\delta>0$, also take $[QP,N)$, of length $\delta<P$
for large $N$. Let $K$ count these intervals. Since $d\ge2$, the
index $0$ is not good, so $K\ge1$. At most the first $d-1$ indices
in each color fail the condition on consecutive residues in that
color. Each unoccupied residue can spoil at most $d$ indices. Hence
\begin{equation}\label{eq:bad}
              K\le (d-1)\cl{Q/w}+d\eta Q+1.
\end{equation}
We use the shared lower digits of Davis~\cite{DStamp} and then
translate the summands to obtain disjoint representations.
Put $z=\cl{(KP)^{1/d}}$ and let $l_1,\ldots,l_K$ be the left
endpoints of the intervals. For $1\le i<d$ put
\[
              D_i=\{az^{i-1}:0\le a<z,\ a\in\Z\},
\]
and put
\[
              D_d=\bigcup_{\nu=1}^{K}
               \{l_\nu+az^{d-1}:a\in\Z,\ 0\le az^{d-1}<P\}.
\]
To represent a target in the $\nu$th interval, subtract $l_\nu$,
divide by $z^{d-1}$ and expand the remainder in base $z$. This gives
one term from each $D_i$. The first $d-1$ lists serve all $K$ intervals.
Since $z^d\ge KP$, their total cost, including $D_d$, satisfies
\begin{equation}\label{eq:repair}
       \sum_{i=1}^d |D_i|\le (d-1)z+K\cl{P/z^{d-1}}\le dz+K.
\end{equation}

We make the representations disjoint without changing their sums.
Let $c_i=i$ for $1\le i<d$ and $c_d=-\binom d2$. These are distinct
nonzero integers with sum zero. Put $c_*=\max_i |c_i|$ and
\[
             L_0=1+2c_*\left(\binom d2+(\lambda-1)d^2\right).
\]
Let $A_1$ be the union modulo $N$ of the sets $D_i+c_i u$ for
$1\le i\le d$ and integers $0\le u<L_0$.

Fix a representation of a target by $y_i\in D_i$. The tuple
$(y_i+c_i u)_{i=1}^d$ has the same sum for every $u$. Suppose fewer
than $\lambda$ disjoint representations have been chosen. A collision
within the next tuple or with an earlier element imposes one of the
congruences
\[
           (c_i-c_j)u\equiv y_j-y_i\pmod N\quad(i<j),
           \qquad c_i u\equiv y-y_i\pmod N
\]
where $y$ is an earlier element. A congruence $au\equiv b\pmod N$
with $a\ne0$ has at most $\gcd(|a|,N)\le |a|$ solutions modulo $N$.
Here $0<|a|\le2c_*$, even when $N$ is composite. There are at most
$\binom d2+(\lambda-1)d^2$ congruences, so at most $L_0-1$ residues
are excluded. For $N\ge L_0$ the allowed range contains $L_0$
distinct residues. Repeating the choice gives all $\lambda$
representations.

\hd{Counting the elements.}
Put $A=A_0\cup A_1$. By Lemmas~\ref{lem:marks} and~\ref{lem:lift},
\begin{align*}
       |A_0|&\le (1+\eta)tQ^{1/d}(1+o(1))(P/g)^{1/d},\\
       \frac{|A_0|}{N^{1/d}}
          &\le (1+\eta)t\left(\frac{\lambda}{\binom td}\right)^{1/d}
                     +o(1).
\end{align*}
By \eqref{eq:repair},
$|A_1|\le L_0(dz+K)\le dL_0(KP)^{1/d}+L_0(d+K)$.
Since $K\le Q+1$ and $N\ge QP$, this and \eqref{eq:bad} give
\begin{equation}\label{eq:small}
    \frac{|A_1|}{N^{1/d}}\le dL_0(K/Q)^{1/d}+o(1),
    \qquad \frac KQ\le\frac{d-1}{w}+d\eta+\frac dQ .
\end{equation}
Here the terms tending to zero are for $N\to\infty$ with the marked
system fixed. The factor $L_0$ depends only on $d,\lambda$.

\hd{Sums with both signs.}
Fix $1\le j<d$. By Lemma~\ref{lem:marks}(iv), the signed sums of
marks with $j$ plus signs have at most $\eta Q$ residues modulo $Q$.
Each has at most $2d+1$ possible integer values in $[-dQ,dQ]$.
For any one such value $a$, Lemma~\ref{lem:lift}(ii) puts all the
corresponding signed sums of integers from the $B_v$ within
$2dP$ of $aP$ for sufficiently large $N$. Thus
\[
            |jA_0-(d-j)A_0|\le (2d+1)(4dP+1)\eta Q .
\]
In a tuple containing an element of $A_1$, specify one position of
such an element and then all the entries. This gives
\begin{equation}\label{eq:finalsign}
        \frac{|jA-(d-j)A|}{N}
         \le (2d+1)(4d+1)\eta+d\frac{|A_1|}{N^{1/d}}
                         \left(\frac{|A|}{N^{1/d}}\right)^{d-1}.
\end{equation}

Finally let $t$ tend to infinity through multiples of $\lambda d!$.
For each such $t$ take $w=t$, $\eta=1/t$ and a system with $Q\ge t^2$.
By \eqref{eq:small}, $K/Q=O_d(1/t)$ and $|A_1|/N^{1/d}$ is at most
$O_{d,\lambda}(t^{-1/d})+o(1)$. Also
\[
        (1+\eta)t\left(\frac{\lambda}{\binom td}\right)^{1/d}
                         \longrightarrow (\lambda d!)^{1/d}.
\]
For the system chosen for $t$, take an integer $N_t$ large enough
that for every $N\ge N_t$ all parts of the construction work and
both size errors are less than $1/t$. We can increase these thresholds
so that they are strictly increasing. For $N_t\le N<N_{t+\lambda d!}$
use the system for $t$. Thus $t\to\infty$ with $N$, and no uniform
estimate in the auxiliary moduli is needed. For all sufficiently
large $N$ we obtain sets satisfying
\[
        \limsup_{N\to\infty}\frac{|A|}{N^{1/d}}\le(\lambda d!)^{1/d},
        \qquad |A_1|=o(N^{1/d}).
\]
Since $\lambda N\le\binom{|A|}{d}\le |A|^d/d!$, the size has the
required asymptotic value. Equation~\eqref{eq:finalsign} now gives
all the signed sum estimates in \eqref{eq:strong}.
\end{proof}

\noindent
Taking $\lambda=1$ gives Theorem~\ref{thm:cyclic} by Section~\ref{sec:reduction}.
In particular, for $d=2$ we obtain $A+A=\Z_N$ and $|A|\sim\sqrt{2N}$
for all large $N$, including primes. For $h\ge3$ we take $d=h-1$ in
Theorem~\ref{thm:cyclic} and apply Lemma~\ref{lem:deletion} and
\eqref{eq:upper} to get $G_k(h)\sim 2k^{h-1}/(h-1)!$.
Section~\ref{sec:reduction} also gives the case $h=2$.

\section*{Acknowledgment}
We are indebted to Cinna Davis for making the constructions developed
with OpenAI Codex publicly available. The signed sums, simultaneous
differences, selection of representations and integer lifting in the
work of Davis~\cite{DStamp}, together with Davis's two-term cyclic
argument~\cite{DGreen}, form the basis of our proof of the cyclic
theorem (Theorem~\ref{thm:cyclic}).

\section*{AI-Use Statement}
The authors developed the reduction of the deletion problem to a
problem on bases for finite cyclic groups, adapted the constructions
of Davis to the higher-order cyclic problem, and developed the proof
structure. ChatGPT assisted in checking  the
manuscript. The authors are completely responsible for the content of
the paper.

\smallskip
\noindent\textit{Computations.} The proofs require no computer search
or computer verification. During preparation, exact arithmetic examples
of the interpolation, carry and congruence calculations were checked
using Python 3.12.16 and SymPy 1.14.0 on Linux x86-64.

\end{document}